\documentclass{article}
\usepackage{graphicx} 
\usepackage[all]{xy}
\usepackage{ulem}
\usepackage{comment}
\usepackage{xcolor}
\usepackage{soul}
\usepackage{amsmath}
\usepackage{stmaryrd}
\usepackage{amsfonts}
\usepackage{amssymb}
\usepackage{amsthm}
\usepackage{amscd}
\usepackage{latexsym}
\usepackage{txfonts}
\usepackage{float}
\usepackage{enumerate}
\usepackage{todonotes}
\usepackage{tabularx}
\usepackage{hyperref}
\usepackage{comment}
\usepackage{bbm}
\theoremstyle{plain}
\newtheorem{theorem}{Theorem}
\newtheorem{lemma}[theorem]{Lemma}

\newtheorem{conj}[theorem]{Conjecture}

\newtheorem*{theorem*}{Theorem}
\theoremstyle{remark}
\theoremstyle{remark} 
\theoremstyle{remark} 
\newcommand{\bb}{\mathbb}
\newcommand{\mcal}{\mathcal}
\newcommand{\mrm}{\mathrm}

\newcommand{\mfk}{\mathfrak}
\newcommand{\ov}{\overline}
\newcommand{\ch}{\mathbf{v}}

\newcommand{\sym}{\operatorname{Sym}}
\newcommand{\cay}{\operatorname{Cay}}
\newcommand{\fix}{\operatorname{Fix}}
\newcommand{\one}{\mathbbm{1}}
\newcommand{\irr}{\operatorname{Irr}}
\newcommand{\psl}{\operatorname{PSL}}
\newcommand{\psu}{\operatorname{PSU}}

\title{A note on ``All 2-transitive groups have the EKR-Module property''}
\author{Venkata Raghu Tej Pantangi}
\date{}

\begin{document}

\maketitle
\begin{abstract}
Meagher--Sin \cite{MS2021} claims that every $2$-transitive group satisfies the {\it EKR module} property. We identify a gap in their proof in the almost-simple case and give a revised argument to address it.
\end{abstract}
\section{Introduction}
An {\it intersecting} family on a finite set $X$ is a collection of subsets of $X$ with no disjoint pairs. It is elementary to see that if $\mcal{F}$ is an intersecting family on $X$, then $|\mcal{F}| \leq 2^{|X|-1}$. This bound is tight and met by the family of subsets containing a specified element. Given positive integers $n,k$ with $n\geq k$, we set $[n]:=\{1,2,\ldots, n\}$ and denote $\binom{[n]}{k}$ to be the family of $k$-subsets of $[n]$. Provided $n>2k$, the seminal Erd\H{o}s--Ko--Rado (EKR) theorem \cite{EKR1961} states that if $\mcal{F}\subset \binom{[n]}{k}$ is intersecting, then $|\mcal{F}|\leq \binom{n-1}{k-1}$, with equality if and only if $\mcal{F}$ is the family of $k$-subsets that contain a specified element of $[n]$.

Intersecting families can be defined in the context of other domains that possess a notion of intersection. For instance, an intersecting family on the finite vector space $\bb{F}_{q}^{n}$ is a family of subspaces in which any two distinct members intersect non-trivially. Frankl and Wilson \cite{FW86} showed that, provided $n>2k$, a maximum-sized intersecting family of $k$-subspaces of $\bb{F}_{q}^{n}$ consists of all $k$-subspaces containing a specified non-zero vector. In other words, a $q$-analogue of the EKR theorem holds in this setting. Such EKR analogues have been established in many different domains; we refer to \cite{Ellissurvey} for a survey. In this note, we deal with intersecting families of permutations.

Let $\sym(n)$ denote the symmetric group on $[n]$. Given $\sigma\in \sym(n)$, we define 
\[\fix(\sigma)=\#\{i\in [n]\ :\ \sigma(i)=i\}.\] A family $\mcal{F} \subset \sym(n)$ is said to be {\it intersecting} if $\fix(\sigma\tau^{-1}) \neq 0$ for all $\sigma,\tau \in \mcal{F}$. Given $(i,j) \in [n]^2$, the {\it star centred at $(i,j)$} is  the intersecting family 
\[\sym(n)[(i,j)]:=\{\sigma\in \sym(n)\ |\ \sigma(i)=j\}.\] We note that $|\sym(n)[(i,j)]|=(n-1)!$. Deza--Frankl \cite{DezaFrankl77} showed that if $\mcal{F} \subset \sym(n)$ is intersecting, then $|\mcal{F}|\leq (n-1)!$, and conjectured that equality holds if and only if $\mcal{F}$ is a star. Independent proofs by Larose and Malvenuto \cite{LaroseMalvenuto2004} and Cameron and Ku \cite{CameronKu2003} resolved this conjecture, thereby establishing an EKR analogue for permutations. 

Let $G  \leq \sym(n)$ be a transitive permutation group. It is natural to investigate the size and structure of maximum intersecting families consisting of elements of $G$. Given $(i,j) \in [n]^{2}$, \[G[(i,j)]:=\{g\in G\ |\ g(i)=j\}\] is an intersecting family of size $|G|/n$; such families are referred to as stars in $G$. The group $G$ is said to satisfy the {\it EKR} property if stars in $G$ are maximum intersecting families in $G$, that is, if $|G|/n$ is an upper bound on the size of any intersecting family in $G$. We say $G$ satisfies the {\it strict-EKR} property if any maximum intersecting family in $G$ is a star in $G$. It is easy to check that all regular subgroups of $\sym(n)$ satisfy the strict-EKR property. Ahmedi and Meagher \cite{AM2015} showed that any permutation group with a regular subgroup satisfies the EKR property. Meagher, Spiga, and Tiep \cite{MST2016} showed that every $2$-transitive group satisfies the EKR property. Among groups satisfying the strict EKR property include $\psl(2,q)$ (see \cite{psl}) and the class of $3$-transitive groups (see \cite{3t} and the references therein).  

Another interesting characterisation observed is the {\it EKR-module} property. Prior to formally defining this, we establish some notation. Given a transitive group $G\leq \sym(n)$ and $S\subset G$, we set $\one_{S}:=\sum_{s \in S}s \in \bb{C}[G]$ and $\one:=\one_{G}$. Let 
\begin{equation}\label{eq:module}
\mfk{M}(G):=\left\langle \{\one_{G[(i,j)]}\ |\ i,j\in [n] \} \right\rangle.
\end{equation}
$G$ is said to satify the EKR module property if $\one_{\mcal{F}} \in \mfk{M}(G)$ for every maximum intersecting set $\mcal{F} \subset G$. This was first defined by Meagher \cite{psu} who established EKR-module property for $\psu(3,q)$ when $q\neq 2,5$. Combining this result with those in \cite{MST2016}, Meagher also established the EKR-module property for every minimal finite 2-transitive group of almost-simple type. She conjectured that the property holds for all finite $2$-transitive groups.

\begin{conj}\label{conj:ekrm}
Every finite $2$-transitive group satisfies the EKR-module property.
\end{conj} 

Meagher and Sin \cite{MS2021} subsequently claimed to prove this conjecture. However, there is a minor gap in the proof, which we address in this note.

In the following section, we describe the approach of Meagher and Sin and identify the gap in their proof. In \S~\ref{sec:fix}, we provide a revised argument addressing this gap.

\section{Review of the Meagher–Sin proof}
We start by recalling some standard facts from representation theory. These can be found in any standard text such as \cite{Isaacsbook}. Let $G\leq \sym(n)$ be a finite transitive permutation group and let $\irr(G)$ denote the set of its irreducible characters. By Maschke's theorem, the group algebra $\bb{C}[G]$ is semisimple. Thus, by the Artin-Wedderburn theorem, it decomposes as a direct sum of its minimal two-sided ideals. Specifically,we have
\begin{equation}\label{eq:awdecom}
\bb{C}[G] = \bigoplus\limits_{\chi \in \irr(G)} \bb{C}[G]e_{\chi},
\end{equation}
where, for each $\chi \in \irr(G)$, 
\begin{equation}\label{eq:idemp}
e_{\chi} = \dfrac{\chi(1)}{|G|} \sum\limits_{g \in G} \chi(g^{-1})g.
\end{equation}
The $e_{\chi}$s are the primitive central idempotents of $\bb{C}[G]$. 

We observe that $\mfk{M}(G)$ (cf. \eqref{eq:module}) is a $2$-sided ideal of $\bb{C}[G]$. Consequently, $\mfk{M}(G)$ is a direct sum of minimal $2$-sided ideals of $\bb{C}[G]$. \cite[Lemma 2.4]{EKRM} shows that
\begin{equation}\label{eq:moduledecom}
\mfk{M}(G)=\bigoplus\limits_{{ \langle \chi,\ \fix \rangle\neq 0}} \bb{C}[G]e_{\chi}.
\end{equation} 

For the remainder of this section, assume that $G$ is $2$-transitive. For $g\in G$, let $\fix(g)$ be the number of points fixed by $g$. Then $\psi_{G}:=\fix -1$ is irreducible. The primitive central idempotent associated with the trivial character is $\dfrac{\sum_{g\in G}g}{|G|}=\dfrac{\one}{|G|}$, and thus \eqref{eq:moduledecom} yields
\[\mfk{M}(G)=\bb{C}[G] \dfrac{\one}{|G|}\bigoplus \bb{C}[G]e_{\psi_{G}}.\] 
 Let $\mcal{F} \subset G$ be a maximum intersecting family. Since $G$ satisfies the EKR property (cf. \cite{MST2016}), we have $|\mcal{F}|= |G|/n$, and thus $\one_{\mcal{F}} \dfrac{\one}{|G|}=\dfrac{\one}{n}$. For convenience, we set $\ch_{\mcal{F}}:=\one_{\mcal{F}}-\dfrac{\one}{n}$. 
It follows that $\one_{\mcal{F}} \in \mfk{M}(G)$ if and only if $\ch_{\mcal{F}} \in \bb{C}[G]e_{\psi_{G}}$. We thus obtain the following characterisation. 
\begin{lemma}[Lemma 2.1 of \cite{MS2021}]\label{lem:ekrchar}
A $2$-transitive group $G$ satisfies the EKR module property if and only if $\ch_{\mcal{F}} \in \bb{C}[G]e_{\psi_{G}}$ for every maximum intersecting family $\mcal{F}\subset G$.    
\end{lemma}

Meagher and Sin's proof of Conjecture~\ref{conj:ekrm} relies on the well known classification of $2$-transitive groups. Burnside showed that a $2$-transitive group has a unique minimal normal subgroup, which is either elementary abelian and regular or non-abelian and simple. 

Suppose that the minimal normal subgroup $K$ of $G$ is regular. Then every maximum intersecting family is a transversal of $K$ in $G$. In \S~3 of \cite{MS2021}, this structural property was used to show that $\ch_{\mcal F}\in\bb C[G]e_{\psi_G}$ for every maximum intersecting family $\mcal F\subseteq G$. Thus, every $2$-transitive group with a regular normal subgroup satisfies the EKR-module property. In fact, this result extends beyond $2$-transitive groups: \cite[\S~3]{EKRM} establishes that every permutation group with a regular normal subgroup satisfies the EKR-module property.

Next, the proof considers $2$-transitive groups of almost simple type. Here, the authors appeal to the classification of almost simple $2$-transitive groups, which follows from the classification of 
finite simple groups. Table~7.4 of \cite{Cameron} lists all almost simple $2$-transitive groups. The minimal normal subgroup $K$ of such a group $G$ is a simple group which is $2$-transitive 
in the given permutation action, except when $G\cong \mrm{P\Gamma L}(2,8)$. As mentioned earlier, the 
EKR-module property has been established in \cite{psu} for minimal $2$-transitive groups, namely, simple $2$-transitive groups and $\mrm{P\Gamma L}(2,8)$. Therefore, to prove 
Conjecture~\ref{conj:ekrm}, it suffices to establish the following.
\begin{theorem}\label{thm:socleEKRM}
Let $G\leq \sym(n)$ be a $2$-transitive group containing a 
non-trivial normal subgroup $K\trianglelefteq G$ which is also 
$2$-transitive. If $K$ has the EKR-module property, then so does $G$.
\end{theorem}

Meagher and Sin's attempt at proving the above utilises spectral graph theory and representation theory. For the remainder of the paper, let $G$ and $K \trianglelefteq G$ be groups satisfying the  premise of Theorem~\ref{thm:socleEKRM}.

By inflation, we regard irreducible characters of $G/K$ as those of $G$: explicitly, for $\theta \in \irr(G/K)$ and $g\in G$, we write $\theta(g)=\theta(gK)$. Set $\psi_{K}:=\psi_{G}|_{K}$. Since $K$ is $2$-transitive, it follows that $\psi_{K} \in \irr(K)$. Thus, by Gallagher's theorem \cite[Corollary 6.17]{Isaacsbook}, it follows that for all $\theta \in \irr(G/K)\subset \irr(G)$, the character $\theta\psi_{G} \in \irr(G)$.

The idempotent $e_{\psi_{K}}=\dfrac{\psi_{K}(1)}{|K|} \sum\limits_{k\in K} \psi_{K}(k^{-1})k\in \bb{C}[K]$ is the primitive central idempotent associated with $\psi_{K} \in \irr(G)$. Considered as an element of $\bb{C}[G]$, we claim that the following decomposition is true.

\begin{lemma}\label{lem:tech}
\[e_{\psi_{K}} = \sum\limits_{\theta \in \irr(G/K)} e_{\theta\psi_{G}} .\]
\end{lemma}
\begin{proof}
Recall that $\rho:=\sum\limits_{\theta\in \irr(G/K)} \theta(1)\theta$ is the regular character of $G/K$. Therefore, we have 
\begin{equation}\label{eq:regcharGK}
\rho(gK) = \begin{cases} [G:K]& \text{if $g\in K$,} \\
0 &\text{otherwise.} \end{cases}
\end{equation}

We have
\begin{align*}
\sum\limits_{\theta \in \irr(G/K)} e_{\theta\psi_{G}} &= \sum\limits_{\theta \in \irr(G/K)} \dfrac{\theta(1)\psi_{G}(1)}{|G|} \theta(g^{-1}) \psi_{G}(g^{-1}) \\
&= \sum\limits_{g\in G} \dfrac{\psi_{G}(1)\psi_{G}(g^{-1})}{|G|} \left(\sum\limits_{\theta} \theta(1) \theta(g^{-1})\right) g \\
&= \sum\limits_{g\in G} \dfrac{\psi_{G}(1)\psi_{G}(g^{-1})}{|G|} \rho(g^{-1}K) g\\
&= \sum\limits_{k\in K} \dfrac{\psi_{K}(k^{-1})}{|G|} [G:K] k\quad (\text{using \eqref{eq:regcharGK} and $\psi_{G}|_{K}=\psi_{K}$})\\
&=\sum\limits_{k\in K} \dfrac{\psi_{K}(k^{-1})}{|K|}  k= e_{\psi_{K}}.
\end{align*}
\end{proof}

The following is the first step in proving Theorem~\ref{thm:socleEKRM}. Meagher--Sin prove it using a combination of character theory and spectral graph theory. We give a purely character-theoretic proof. 

\begin{lemma}\label{lem:ekrmgint1}
If $\mcal{F}\subset G$ is a maximum intersecting family, then
\begin{equation*}
\ch_{F} \in \bigoplus\limits_{\theta \in \irr(G/K)} \bb{C}[G]e_{\theta\psi_{G}} \quad \text{}.
\end{equation*}
\end{lemma} 
\begin{proof}
By Lemma~\ref{lem:ekrchar}, since $K$ satisfies the EKR-module property, we have 
\begin{equation}\label{eq:Kekrm}
\ch_{\mcal{X}}:= \one_{\mcal{X}}-\dfrac{\one_{K}}{n} \in \bb{C}[K]e_{\psi_{K}}\quad \text{for every maximum intersecting $\mcal{X}\subset K$}.
\end{equation} 

Let $\mcal{F}\subset G$ be a maximum intersecting set. If $\bigcup_{i=1}^{[G:K]} x_{i}K$ is the decomposition of $G$ into $K$-cosets, then $\mcal{F}_{i}= x_{i}^{-1}(\mcal{F}\cap x_{i}K)$ is an intersecting set of permutations in $K$. Since $K$ and $G$ are $2$-transitive, they satisfy the EKR property, and thus $|\mcal{F}|=|G|/n$ and $|\mcal{F}_{i}|\leq |K|/n$. Thus, we have
\[|G|/n = |\mcal{F}| =\sum |\mcal{F}_{i}| \leq [G:K]\dfrac{|K|}{n}=|G|/n.\] Therefore, we must have $|F_{i}|=|K|/n$ for all $i$, and thus $F_{i}$ is a maximum intersecting set of permutations in $K$.

Using \eqref{eq:Kekrm}, we have

\begin{equation}\label{eq:ekrmgint}
\ch_{F} \in \sum x_{i}\bb{C}[K]e_{\psi_{K}} = \left(\sum x_{i}\bb{C}[K]\right) e_{\psi_{K}}= \bb{C}[G]e_{\psi_{K}}.
\end{equation}
The result now follows using Lemma~\ref{lem:tech}. 
\end{proof}

By Lemma~\ref{lem:ekrmgint1}, Theorem~\ref{thm:socleEKRM} follows by showing that $\ch_{F}e_{\theta\psi_{G}}=0$ for all maximum intersecting families $\mcal{F}\subset G$ and for all non-trivial $\theta\in \irr(G)$. This is attempted by shifting the problem to graph theory.   

A {\it derangement} is an element $d\in G$ such that $\fix(d)=0$. We denote the set of derangements in $G$ by $D_G$. Observe that intersecting families of permutations in $G$ are precisely the independent sets of the Cayley graph $\Gamma_G:=\cay(G,D_G)$. Let $A_G$ denote the adjacency matrix of $\Gamma_G$. Identifying $\bb C[G]$ with $\bb C^{|G|}$ using the elements of $G$ as a basis, we may regard $A_G$ as the matrix representing the linear operator given by left multiplication by $\one_{D_G}$. In other words,
\[
A_G(x)=\one_{D_G}x,\qquad x\in\bb C[G].
\]
The following well-known description of the eigenvalues and eigenspaces of $A_G$, in terms of the irreducible characters of $G$, is attributed to Babai \cite{Babai} and Diaconis--Shahshahani \cite{DS}. We regard characters of $G$ as linear functionals on $\bb{C}[G]$ by extending them linearly. Specifically, for every complex character $\chi$ of $G$, we define
\[
\chi\left(\sum_{g\in G}a_g g\right)
=\sum_{g\in G}a_g\chi(g),
\qquad a_g\in\bb{C}.
\]

\begin{lemma}[Babai, Diaconis--Shahshahani]\label{lem:evalue}
Given $\chi\in \irr(G)$, we have $A_{G}v=\lambda_{\chi} v$ for every  $v \in \bb{C}[G]e_{\chi}$, where $\lambda_{\chi}=\dfrac{\chi(\one_{D_{G}})}{\chi(1)}$.
\end{lemma}

We now compute some eigenvalues of $A_{G}$.

\begin{lemma}\label{lem:evaluetheta}
Given $\theta \in \irr(G/N)$, we have $\lambda_{\theta\psi_{G}}\geq -\dfrac{|D_{G}|}{(n-1)},$ with equality if and only if $\theta$ is trivial.
\end{lemma}
\begin{proof}
Since $\psi_{G}=\fix-1$, we have 
\[\lambda_{\theta\psi_{G}}= \sum\limits_{d\in D_{G}} \dfrac{\theta(d)\psi_{G}(d)}{\psi_{G}(1)\theta(1)}= -\sum\limits_{d\in D_{G}} \dfrac{\theta(d)}{(n-1)\theta(1)}.\] 
It is well known that $\Re(\theta(d))\leq \theta(1)$ (here $\Re(x)$ denotes the real part of $x$ for all $x\in \bb{C}$), with equality if and only if $d \in \operatorname{Ker}(\theta)$. Since $D_{G}$ is inverse-closed, we have $\sum\limits_{d \in D_{G}} \theta(d) = \sum\limits_{d \in D_{G}} \Re(\theta(d))$. Therefore, 
$\lambda_{\theta\psi_{G}} \geq -\dfrac{|D_{G}|}{(n-1)},$ with equality if and only if $D_{G} \subset \operatorname{Ker}(\theta)$.

We have $K\trianglelefteq \operatorname{Ker}(\theta)\trianglelefteq G$, and so $\operatorname{Ker}(\theta)$ is $2$-transitive. Therefore, by Lemma~4.2 of \cite{MS2021}, $D_{G} \subset \operatorname{Ker}(\theta)$ if and only if $\theta$ is trivial. This completes the proof.
\end{proof}  

We now conclude the following characterisation.
\begin{lemma}
$G$ satisfies the EKR-module property if and only if $A_{G} \ch_{\mcal{F}}=\dfrac{-|D_{G}|}{(n-1)}\ch_{\mcal{F}}$ for every maximum intersecting family $\mcal{F}\subset G$.
\end{lemma}
\begin{proof}
First we assume that $G$ satisfies the EKR-module property. Given a maximum intersecting family $\mcal{F}$, by Lemma~\ref{lem:ekrchar}, we have $\ch_{\mcal{F}} \in \bb{C}[G]e_{\psi_{G}}$. By Lemma~\ref{lem:evalue} and Lemma~\ref{lem:evaluetheta}, we have
\[A_{G} \ch_{\mcal{F}}=\lambda_{\psi_{G}}\ch_{\mcal{F}}=\dfrac{-|D_{G}|}{(n-1)}\ch_{\mcal{F}}.\]

We now assume $A_{G} \ch_{\mcal{F}}=\dfrac{-|D_{G}|}{(n-1)}\ch_{\mcal{F}}$ for every maximum intersecting family $\mcal{F}\subset G$. Consider a maximum intersecting family $\mcal{F} \subset G$.
By Lemma~\ref{lem:ekrmgint1}, we have
\[\mcal{F} \in M:=\bigoplus\limits_{\theta \in \irr(G/K)} \bb{C}[G]e_{\theta\psi_{G}}.\]
By Lemma~\ref{lem:evalue} and Lemma~\ref{lem:evaluetheta}, if $v\in M$ is a $-|D_{G}|/(n-1)$-eigenvector of $A_{G}$, then $v \in \bb{C}[G]e_{\psi_{G}}$. Thus,  $\ch_{\mcal{F}} \in \bb{C}[G]e_{\psi}$. The result now follows by Lemma~\ref{lem:ekrchar}.
\end{proof}

Thus, the EKR-module property of $G$ follows from the following result.
\begin{lemma}[Lemma 4.1 \cite{MS2021}]\label{lem:balencedevector}
If $\mcal{F} \subset G$ is a maximum intersecting family, then
$A_{G} \ch_{\mcal{F}}=\dfrac{-|D_{G}|}{(n-1)}\ch_{\mcal{F}}$ 
\end{lemma}

We now discuss a gap in the proof of this result given in \cite{MS2021}. 
\subsection{Gap in \cite{MS2021}'s proof of Lemma~\ref{lem:balencedevector}}
We describe Meagher and Sin's attempt to prove Lemma~\ref{lem:balencedevector}. The authors observe that the condition 
\[A_{G} \ch_{\mcal{F}}=\dfrac{-|D_{G}|}{(n-1)}\ch_{\mcal{F}}\] follows if $\Pi=\{\mcal{F},\ G\setminus \mcal{F}\}$ is an equitable partition of the vertex set of $\Gamma_{G}$; that is, if every element of $G\setminus \mcal{F}$ has exactly $\dfrac{|D_{G}|}{(n-1)}$ neighbours in $\mcal{F}$. The proof of Lemma~4.1 of \cite{MS2021} claims that this partition is equitable, but the argument has a gap.

Let $A_{\Pi}$ denote the quotient matrix associated with $\Pi$. By a well-known consequence \cite[Corollary~2.3]{Hae} of the Cauchy interlacing theorem, it follows that that the eigenvalues of $A_{\Pi}$ interlace those of $A_{G}$. Moreover, tight interlacing implies $\Pi$ is an equitable partition. In the proof of \cite[Lemma 4.1]{MS2021}, the authors claim that the interlacing is tight because the eigenvalues $-|D_{G}|/(n-1)$ and $|D_{G}|$ of $A_{\Pi}$ are also eigenvalues of $A_{G}$. However, by definition, the interlacing is tight if and only if $-|D_{G}|/(n-1)$ is the least eigenvalue of $A_{G}$. The authors have not established that $-|D_{G}|/(n-1)$ is the least eigenvalue. In fact, this need not hold when $G=\psu(3,q)$, see \cite{psu} for details. 

In the next section, we provide an alternative proof of Theorem~\ref{thm:socleEKRM} that does not require Lemma~\ref{lem:balencedevector}.

\section{Proof of Theorem~\ref{thm:socleEKRM}}\label{sec:fix}
We equip $\bb{C}[G]$ with the standard hermitian inner product $[\ ,\ ]$ satisfying 
\[
\left[\sum_{g\in G} a_{g}g,\ \sum_{g\in G} b_{g}g \right] = \sum_{g\in G} a_{g} \ov{b_{g}}\quad \text{for all $a_{g},b_{g} \in \bb{C}.$} 
\]

We recall that $A_{G}$ is the adjacency matrix of the derangement graph $\Gamma_{G}$. Since $\mcal{F}$ is an independent set of size $|G|/n$, we have $\left[\one_{\mcal{F}}, A_{G} \one_{\mcal{F}}\right] =0$ and $\left[\one_{\mcal{F}}, A_{G} \one \right] =|D_{G}||G|/n$. Since $\Gamma_{G}$ is $|D_{G}|$-regular, we also have $\left[\one, A_{G} \one  \right]=|D_{G}|$. Thus, 
\begin{equation}\label{eq:rayleigh}
\left[\ch_{\mcal{F}},\ A_{G} \ch_{\mcal{F}} \right] = -\dfrac{|D_{G}|}{(n-1)} \left[\ch_{\mcal{F}},\  \ch_{\mcal{F}} \right]
\end{equation}

By Lemma~\ref{lem:ekrmgint1}, for each $\theta \in \irr(G/K)$, there exists a unique $x_{\theta}\in \bb{C}[G]e_{\theta\psi_{G}}$
\[\ch_{\mcal{F}}= \sum\limits_{\theta \in \irr(G/K)} x_{\theta}.\] 

By orthogonality of irreducible characters, $\bb{C}[G]e_{\theta_{1} \psi_{G}} \perp \bb{C}[G]e_{\theta_{2} \psi_{G}}$ for every distinct $\theta_{1},\theta_{2}\in \irr(G/K)$. 
Thus, we have
\begin{align}\label{eq:1}
\left[\ch_{\mcal{F}},\ \ch_{\mcal{F}} \right]= \sum\limits_{\theta \in \irr(G/K)}  ||x_{\theta}||^{2}  
\end{align}

By Lemma~\ref{lem:evalue}, each $x_{\theta}$ is a $\lambda_{\theta\psi_{G}}$-eigenvector for $A_{G}$. Therefore, 
\begin{align}\label{eq:2}
\left[\ch_{\mcal{F}},\ A_{G}\ch_{\mcal{F}} \right]= \sum\limits_{\theta \in \irr(G/K)}  \lambda_{\theta\psi_{G}}||x_{\theta}||^{2}  
\end{align}

Applying \eqref{eq:1} and \eqref{eq:2} in \eqref{eq:rayleigh} yields
\begin{align}\label{eq:penul}
 \sum\limits_{\theta \in \irr(G/K)} \left(\lambda_{\theta} + \dfrac{|D_{G}|}{n-1} \right) ||x_{\theta}||^{2} =0.    
\end{align}
By applying Lemma~\ref{lem:evaluetheta}, it follows that
$x_{\theta}=0$ for all $\theta\neq 1$ and thus $\ch_{\mcal{F}}=x_{\psi_{G}} \in \bb{C}[G]e_{\psi_{G}}$. Therefore, by Lemma~\ref{lem:ekrchar}, it follows that $G$ satisfies the EKR module property.

\paragraph*{Acknowledgements.}The author thanks Karen Meagher and Peter Sin for fruitful discussions.

\paragraph*{AI Usage declaration.}The author used ChatGPT to explore proof strategies, assist in the development and presentation of some arguments, and improve the clarity of the exposition. All mathematical statements and arguments were critically reviewed and verified by the author, who take full responsibility for the contents of this paper.
\bibliographystyle{plainurl} 
\bibliography{ref}

@article {Hae,
    AUTHOR = {Haemers, Willem H.},
     TITLE = {Interlacing eigenvalues and graphs},
   JOURNAL = {Linear Algebra Appl.},
  FJOURNAL = {Linear Algebra and its Applications},
    VOLUME = {226/228},
      YEAR = {1995},
     PAGES = {593--616},
      ISSN = {0024-3795,1873-1856},
   MRCLASS = {05C50},
  MRNUMBER = {1344588},
MRREVIEWER = {Yuan\ Hong},
       DOI = {10.1016/0024-3795(95)00199-2},
       URL = {https://doi.org/10.1016/0024-3795(95)00199-2},
}

@article {DS,
    AUTHOR = {Diaconis, Persi and Shahshahani, Mehrdad},
     TITLE = {Generating a random permutation with random transpositions},
   JOURNAL = {Z. Wahrsch. Verw. Gebiete},
  FJOURNAL = {Zeitschrift f\"ur Wahrscheinlichkeitstheorie und Verwandte
              Gebiete},
    VOLUME = {57},
      YEAR = {1981},
    NUMBER = {2},
     PAGES = {159--179},
      ISSN = {0044-3719},
   MRCLASS = {60C05 (60J15)},
  MRNUMBER = {626813},
MRREVIEWER = {Lars\ Holst},
       DOI = {10.1007/BF00535487},
       URL = {https://doi.org/10.1007/BF00535487},
}

@article {Babai,
    AUTHOR = {Babai, L\'aszl\'o},
     TITLE = {Spectra of {C}ayley graphs},
   JOURNAL = {J. Combin. Theory Ser. B},
  FJOURNAL = {Journal of Combinatorial Theory. Series B},
    VOLUME = {27},
      YEAR = {1979},
    NUMBER = {2},
     PAGES = {180--189},
      ISSN = {0095-8956,1096-0902},
   MRCLASS = {05C25 (05C50)},
  MRNUMBER = {546860},
MRREVIEWER = {L\'aszl\'o\ Lov\'asz},
       DOI = {10.1016/0095-8956(79)90079-0},
       URL = {https://doi.org/10.1016/0095-8956(79)90079-0},
}

@book {Cameron,
    AUTHOR = {Cameron, Peter J.},
     TITLE = {Permutation groups},
    SERIES = {London Mathematical Society Student Texts},
    VOLUME = {45},
 PUBLISHER = {Cambridge University Press, Cambridge},
      YEAR = {1999},
     PAGES = {x+220},
      ISBN = {0-521-65302-9; 0-521-65378-9},
   MRCLASS = {20B40},
  MRNUMBER = {1721031},
MRREVIEWER = {Miguel\ \'A.\ Borges-Trenard},
       DOI = {10.1017/CBO9780511623677},
       URL = {https://doi.org/10.1017/CBO9780511623677},
}

@article {EKR1961,
    AUTHOR = {Erd{\H{o}}s, P. and Ko, Chao and Rado, R.},
     TITLE = {Intersection theorems for systems of finite sets},
   JOURNAL = {Quart. J. Math. Oxford Ser. (2)},
  FJOURNAL = {The Quarterly Journal of Mathematics. Oxford. Second Series},
    VOLUME = {12},
      YEAR = {1961},
     PAGES = {313--320},
      ISSN = {0033-5606,1464-3847},
   MRCLASS = {04.60},
  MRNUMBER = {140419},
MRREVIEWER = {S.\ Ginsburg},
       DOI = {10.1093/qmath/12.1.313},
       URL = {https://doi.org/10.1093/qmath/12.1.313},
}

@article {MS2021,
    AUTHOR = {Meagher, Karen and Sin, Peter},
     TITLE = {All 2-transitive groups have the {EKR}-module property},
   JOURNAL = {J. Combin. Theory Ser. A},
  FJOURNAL = {Journal of Combinatorial Theory. Series A},
    VOLUME = {177},
      YEAR = {2021},
     PAGES = {Paper No. 105322, 21},
      ISSN = {0097-3165,1096-0899},
   MRCLASS = {05E18 (05D05)},
  MRNUMBER = {4139112},
MRREVIEWER = {Christian\ Lavault},
       DOI = {10.1016/j.jcta.2020.105322},
       URL = {https://doi.org/10.1016/j.jcta.2020.105322},
}

@article {MST2016,
    AUTHOR = {Meagher, Karen and Spiga, Pablo and Tiep, Pham Huu},
     TITLE = {An {E}rd{\H{o}}s--{K}o--{R}ado theorem for finite 2-transitive
              groups},
   JOURNAL = {European J. Combin.},
  FJOURNAL = {European Journal of Combinatorics},
    VOLUME = {55},
      YEAR = {2016},
     PAGES = {100--118},
      ISSN = {0195-6698,1095-9971},
   MRCLASS = {05E18 (05C25 05D05)},
  MRNUMBER = {3474795},
MRREVIEWER = {Luke\ Morgan},
       DOI = {10.1016/j.ejc.2016.02.005},
       URL = {https://doi.org/10.1016/j.ejc.2016.02.005},
}

@book {Isaacsbook,
    AUTHOR = {Isaacs, I. Martin},
     TITLE = {Character theory of finite groups},
      NOTE = {Corrected reprint of the 1976 original [Academic Press, New
              York; MR0460423]},
 PUBLISHER = {AMS Chelsea Publishing, Providence, RI},
      YEAR = {2006},
     PAGES = {xii+310},
      ISBN = {978-0-8218-4229-4; 0-8218-4229-3},
   MRCLASS = {20-02 (20C05 20C15 20C20 20C25)},
  MRNUMBER = {2270898},
       DOI = {10.1090/chel/359},
       URL = {https://doi.org/10.1090/chel/359},
}

@article {CameronKu2003,
    AUTHOR = {Cameron, Peter J. and Ku, C. Y.},
     TITLE = {Intersecting families of permutations},
   JOURNAL = {European J. Combin.},
  FJOURNAL = {European Journal of Combinatorics},
    VOLUME = {24},
      YEAR = {2003},
    NUMBER = {7},
     PAGES = {881--890},
      ISSN = {0195-6698,1095-9971},
   MRCLASS = {20B30 (05A05)},
  MRNUMBER = {2009400},
MRREVIEWER = {Andrea\ Lucchini},
       DOI = {10.1016/S0195-6698(03)00078-7},
       URL = {https://doi.org/10.1016/S0195-6698(03)00078-7},
}

@article {DezaFrankl77,
    AUTHOR = {Frankl, P\'eter and Deza, Mikhail},
     TITLE = {On the maximum number of permutations with given maximal or
              minimal distance},
   JOURNAL = {J. Combinatorial Theory Ser. A},
  FJOURNAL = {Journal of Combinatorial Theory. Series A},
    VOLUME = {22},
      YEAR = {1977},
    NUMBER = {3},
     PAGES = {352--360},
      ISSN = {0097-3165},
   MRCLASS = {05A10},
  MRNUMBER = {439648},
MRREVIEWER = {Luc\ Teirlinck},
       URL = {http://www.sciencedirect.com/science/article/pii/0097316577900097},
}

@article {LaroseMalvenuto2004,
    AUTHOR = {Larose, Benoit and Malvenuto, Claudia},
     TITLE = {Stable sets of maximal size in {K}neser-type graphs},
   JOURNAL = {European J. Combin.},
  FJOURNAL = {European Journal of Combinatorics},
    VOLUME = {25},
      YEAR = {2004},
    NUMBER = {5},
     PAGES = {657--673},
      ISSN = {0195-6698,1095-9971},
   MRCLASS = {05C69 (05C62)},
  MRNUMBER = {2061391},
MRREVIEWER = {Martin\ Klazar},
       DOI = {10.1016/j.ejc.2003.10.006},
       URL = {https://doi.org/10.1016/j.ejc.2003.10.006},
}

@article {FW86,
    AUTHOR = {Frankl, P. and Wilson, R. M.},
     TITLE = {The {E}rd{\H{o}}s--{K}o--{R}ado theorem for vector spaces},
   JOURNAL = {J. Combin. Theory Ser. A},
  FJOURNAL = {Journal of Combinatorial Theory. Series A},
    VOLUME = {43},
      YEAR = {1986},
    NUMBER = {2},
     PAGES = {228--236},
      ISSN = {0097-3165,1096-0899},
   MRCLASS = {05A05},
  MRNUMBER = {867648},
MRREVIEWER = {G.\ F.\ Clements},
       DOI = {10.1016/0097-3165(86)90063-4},
       URL = {https://doi.org/10.1016/0097-3165(86)90063-4},
}

@incollection {Ellissurvey,
    AUTHOR = {Ellis, David},
     TITLE = {Intersection problems in extremal combinatorics: theorems,
              techniques and questions old and new},
 BOOKTITLE = {Surveys in combinatorics 2022},
    SERIES = {London Math. Soc. Lecture Note Ser.},
    VOLUME = {481},
     PAGES = {115--173},
 PUBLISHER = {Cambridge Univ. Press, Cambridge},
      YEAR = {2022},
      ISBN = {978-1-009-09622-5},
   MRCLASS = {05D05},
  MRNUMBER = {4421401},
  URL ={https://doi.org/10.1017/9781009093927.005}
}

@article {AM2015,
    AUTHOR = {Ahmadi, Bahman and Meagher, Karen},
     TITLE = {The {E}rd{\H{o}}s--{K}o--{R}ado property for some permutation
              groups},
   JOURNAL = {Australas. J. Combin.},
  FJOURNAL = {The Australasian Journal of Combinatorics},
    VOLUME = {61},
      YEAR = {2015},
     PAGES = {23--41},
      ISSN = {1034-4942,2202-3518},
   MRCLASS = {20B35 (05A05 05C25 05D05 20B05)},
  MRNUMBER = {3286446},
MRREVIEWER = {Gary\ L.\ Walls},
}

@article {psl,
    AUTHOR = {Long, Ling and Plaza, Rafael and Sin, Peter and Xiang, Qing},
     TITLE = {Characterization of intersecting families of maximum size in
              {$PSL(2, q)$}},
   JOURNAL = {J. Combin. Theory Ser. A},
  FJOURNAL = {Journal of Combinatorial Theory. Series A},
    VOLUME = {157},
      YEAR = {2018},
     PAGES = {461--499},
      ISSN = {0097-3165,1096-0899},
   MRCLASS = {05D05},
  MRNUMBER = {3780424},
MRREVIEWER = {Norihide\ Tokushige},
       DOI = {10.1016/j.jcta.2018.03.006},
       URL = {https://doi.org/10.1016/j.jcta.2018.03.006},
}

@article {3t,
    AUTHOR = {Pantangi, Venkata Raghu Tej},
     TITLE = {All 3-transitive groups satisfy the strict-{E}rd{\H{o}}s--{K}o--{R}ado property},
   JOURNAL = {European J. Combin.},
  FJOURNAL = {European Journal of Combinatorics},
    VOLUME = {124},
      YEAR = {2025},
     PAGES = {Paper No. 104057, 20},
      ISSN = {0195-6698,1095-9971},
   MRCLASS = {05C25 (05C35 20B25)},
  MRNUMBER = {4796696},
MRREVIEWER = {Timothy\ Y.\ Chow},
       DOI = {10.1016/j.ejc.2024.104057},
       URL = {https://doi.org/10.1016/j.ejc.2024.104057},
}

@article {EKRM,
    AUTHOR = {Li, Cai-Heng and Pantangi, Venkata Raghu Tej},
     TITLE = {On the {EKR}-module property},
   JOURNAL = {Algebr. Comb.},
  FJOURNAL = {Algebraic Combinatorics},
    VOLUME = {7},
      YEAR = {2024},
    NUMBER = {2},
     PAGES = {577--596},
      ISSN = {2589-5486},
   MRCLASS = {05E16 (05D05)},
  MRNUMBER = {4741929},
       DOI = {10.5802/alco.339},
       URL = {https://doi.org/10.5802/alco.339},
}

@article {psu,
    AUTHOR = {Meagher, Karen},
     TITLE = {An {E}rd{\H{o}}s--{K}o--{R}ado theorem for the group {${\rm
              PSU}(3,q)$}},
   JOURNAL = {Des. Codes Cryptogr.},
  FJOURNAL = {Designs, Codes and Cryptography. An International Journal},
    VOLUME = {87},
      YEAR = {2019},
    NUMBER = {4},
     PAGES = {717--744},
      ISSN = {0925-1022,1573-7586},
   MRCLASS = {05C35 (05C69 20B05)},
  MRNUMBER = {3923591},
MRREVIEWER = {Cheryl\ E.\ Praeger},
       DOI = {10.1007/s10623-018-0537-7},
       URL = {https://doi.org/10.1007/s10623-018-0537-7},
}
\end{document}